\documentclass{amsart}
\usepackage{amsfonts}
\usepackage{amsmath}
\usepackage{enumerate}
\usepackage{amsthm}
\usepackage{hyperref}
\usepackage{cite}

\begin{document}

\newtheorem{definition}{Definition}[section]
\newtheorem{theorem}[definition]{Theorem}
\newtheorem{proposition}[definition]{Proposition}
\newtheorem{remark}[definition]{Remark}
\newtheorem{lemma}[definition]{Lemma}
\newtheorem{corollary}[definition]{Corollary}
\newtheorem{example}[definition]{Example}

\numberwithin{equation}{section}

\title[Nonpositive curvature and hyperbolicity...]{Nonpositive curvature and hyperbolicity on compact K\"ahler manifolds}
\author{Yuxin Dong,\ Weike Yu}

\thanks{Y. Dong is supported by NSFC (No. 12171091), and W. Yu is supported by NSFC (No. 12501075), Basic Research Program of Jiangsu (No. BK20250644), Natural Science Foundation of the Jiangsu Higher Education Institutions of China (No. 25KJB110008), the start-up research funds from Nanjing Normal University with account No. 184080H201B160.}
\date{}

\begin{abstract}
Let $(M^n,\omega)$ be a compact K\"ahler manifold of complex dimension $n$ with nonpositive sectional curvature. We prove that if $M$ is of general type, then $\omega$ can be smoothly deformed within its K\"ahler class to metrics of strictly negative holomorphic sectional curvature. We also construct a Hermitian metric conformal to $\omega$ with strictly negative Chern holomorphic sectional curvature. As a consequence, $M$ is Kobayashi hyperbolic. Furthermore, we show that $M$ is Kobayashi hyperbolic if and only if it is of general type.

\end{abstract}
\keywords{K\"ahler manifold, Kobayashi hyperbolicity, nonpositive sectional curvature.}
\subjclass[2010]{32Q45, 53C55.}
\maketitle
\section{Introduction}
Suppose that $(M^n,\omega)$ is a compact connected K\"ahler manifold of complex dimension $n\geq 1$. Denote by $g$ the Riemannian metric associated with $\omega$, i.e., $\omega(X,Y)=g(JX,Y)$, where $J$ is the complex structure of $M$. Let $K_M$ be the canonical line bundle and $\kappa(M)$ the Kodaira dimension of $M$. Recall that $M$ is of general type if $\kappa(M)=n$, equivalently, if $K_M$ is big.

Let $(\mathbb{D}, ds^2_{\mathbb{D}})$ be the unit disc in $\mathbb{C}$ with the Poincar\'e metric $ds^2_{\mathbb{D}}|_z=\frac{dz\otimes d\bar{z}}{(1-|z|^2)^2}$ and write $f'(z)=df_z(\frac{\partial}{\partial z})$ for a holomorphic map $f:\mathbb{D}\to M$. Let $k_M$ denote the Kobayashi--Royden pseudometric, i.e.,
\begin{align*}
k_M(x, V)=\inf\left\{\frac{1}{a}\Big|\ a>0,  \exists f:\mathbb{D}\to M\  holomorphic,\ f(0)=x, f'(0)=aV\right\}.
\end{align*}
A complex manifold $M$ is said to be Kobayashi hyperbolic if its Kobayashi pseudodistance is a distance. By Brody's theorem \cite{Brody}, $M$ is Kobayashi hyperbolic if and only if every holomorphic map from $\mathbb{C}$ into $M$ is constant. It is well known that a compact K\"ahler manifold with negative holomorphic sectional curvature is Kobayashi hyperbolic (cf. \cite{Kobayashi}). When the sectional curvature is nonpositive, the holomorphic sectional curvature may vanish in some directions. In \cite[p.~222, Conjecture~2]{Zheng}, F. Zheng formulated the following conjecture:
\begin{quote}
\itshape
Let $(M^n, \omega)$ be a compact K\"ahler manifold with nonpositive sectional curvature. If $M$ is of general type, then $M$ is Kobayashi hyperbolic.
\end{quote}
In \cite[Theorem 2]{Zheng}, Zheng  proved the above conjecture in complex dimension two by using a result of Lu and Yau \cite{LuYau} on holomorphic curves in surfaces of general type. In this paper, we establish the following theorem in arbitrary dimension.
\begin{theorem}\label{thm1.1}
Let $(M^n,\omega)$ be a compact K\"ahler manifold of complex dimension $n\geq 1$ with nonpositive sectional curvature. Then the following statements are equivalent:
\begin{enumerate}
\item $M$ is Kobayashi hyperbolic.
\item  $M$ is of general type.
\item $K_M$ is ample.
\item There exists a Hermitian metric $\hat{\omega}$ conformal to $\omega$ with negative Chern holomorphic sectional curvature.
\item There exists a K\"ahler metric $\hat{\omega}$ in the K\"ahler class $[\omega]$ with negative holomorphic sectional curvature.
\end{enumerate}
Here Chern holomorphic sectional curvature is defined by the first equality in \eqref{eq:hsc}.
\end{theorem}
In the theorem above, $ (2)\Leftrightarrow (3)$ was proved by Zheng in \cite{Zheng}.  Both $(4) \Rightarrow (1)$ and $(5)\Rightarrow (1)$ hold, since a compact Hermitian manifold with negative Chern holomorphic sectional curvature is Kobayashi hyperbolic (cf. \cite{Kobayashi}). In this paper, we prove the remaining implications $(2)\Rightarrow (4)$, $(2)\Rightarrow (5)$, $(1)\Rightarrow (2)$.

\begin{remark}
The implication $(2)\Rightarrow(1)$ in Theorem \ref{thm1.1} can also be deduced from the results of Kobayashi \cite{Kobayashi1}, Zheng \cite{Zheng} and Liu \cite{Liu}.
Indeed, suppose that $M$ is of general type but is not Kobayashi hyperbolic. By \cite{Kobayashi1}, there exists a totally geodesic isometric holomorphic immersion $f\colon\mathbb{C}\to M$.
Since $\mathbb{C}$ is flat, the holomorphic sectional curvature of $\omega$ vanishes along the tangent directions of $f$.
It follows from \eqref{eq:nullity} that $f^*\rho_\omega=0$. Since $\omega$ has nonpositive holomorphic bisectional curvature
by \eqref{eq:bis}, Liu's splitting theorem \cite{Liu} implies that the universal cover of $M$ splits holomorphically and isometrically as $\mathbb{C}\times N$. Thus the Ricci tensor of $\omega$ is
degenerate everywhere on $M$, contradicting \cite[Lemma 2]{Zheng}. Our approach yields the stronger conclusions $(4)$ and $(5)$ in Theorem \ref{thm1.1}.
\end{remark}

According to Theorem \ref{thm1.1}, on a compact K\"ahler manifold of general type with nonpositive sectional curvature, there exists a Hermitian metric $\tilde{\omega}$ conformal to $\omega$ with negative Chern holomorphic sectional curvature. Applying Yau's Schwarz lemma \cite[Theorem 2']{Yau} to the holomorphic map $f: (\mathbb{D}, ds^2_{\mathbb{D}}) \to (M, \tilde{\omega})$, we obtain the following Schwarz lemma:

\begin{corollary}\label{cor1.4}
Let $(M^n,\omega)$ be a compact K\"ahler manifold of general type with nonpositive sectional curvature. Then there exists a constant $C>0$ such that for every holomorphic map $f:\mathbb{D}\to M$, we have
\begin{equation}\label{1.1}
 |f'(z)|_\omega^2\leq\frac{C}{(1-|z|^2)^2},\quad \forall\ z\in\mathbb{D},
\end{equation}
where $f'(z)=df_z(\frac{\partial}{\partial z})$. Furthermore, for any $x\in M$ and $V\in T^{1,0}_xM$, we have
\begin{equation}\label{1.2}
 k_M(x,V)\geq\frac{1}{\sqrt C}|V|_\omega.
\end{equation}
In particular, $M$ is Kobayashi hyperbolic.
\end{corollary}

\section{Preliminaries}\label{sec:prelim}

Let $(M^n,\omega)$ be a K\"ahler manifold. Denote by $g$ the Riemannian metric associated with $\omega$, i.e., $\omega(X,Y)=g(JX,Y)$, where $J$ is the complex structure of $M$. Denote by $\nabla$ the
Levi-Civita connection of $g$ and extend $g$ and $\nabla$ by
$\mathbb{C}$-linearity to the complexified tangent bundle. We use the convention
\begin{equation}\label{eq:curv}
 R(X,Y)Z=\nabla_X\nabla_YZ-\nabla_Y\nabla_XZ-\nabla_{[X,Y]}Z.
\end{equation}
For any real tangent vectors $X,Y,Z,W$, set
\begin{equation}\label{eq:pair}
 \begin{aligned}
 \mathcal{R}(X\wedge Y,Z\wedge W)&=g(R(X,Y)W,Z),\\
 Q(X,Y)&=\mathcal{R}(X\wedge Y,X\wedge Y).
 \end{aligned}
\end{equation}
In particular, $Q(X,Y)$ is the sectional curvature of the plane
spanned by $X,Y$ if $X,Y$ are orthonormal. For $V,W\in T^{1,0}_xM$,
we write
\[
 R(V,\bar V,W,\bar W)=g(R(V,\bar V)W,\bar W).
\]
We use $|V|_\omega^2=g(V,\bar V)$. When $|V|_\omega=|W|_\omega=1$,
the holomorphic sectional curvature
and the holomorphic bisectional curvature are given by
\begin{equation}\label{eq:HB}
 H_\omega(V)=R(V,\bar V,V,\bar V),\qquad
 B_\omega(V,W)=R(V,\bar V,W,\bar W).
\end{equation}
For a nonzero vector, $H_\omega(V)$ stands for
$H_\omega(V/|V|_\omega)$. We denote by $Ric_\omega$ the Ricci tensor
and by $\rho_\omega$ its corresponding $(1,1)$-form. Thus
\begin{equation}\label{eq:ricci}
 \rho_\omega(X,Y)=Ric_g(JX,Y),\qquad
 -\sqrt{-1}\rho_\omega(V,\bar V)=Ric_\omega(V,\bar V).
\end{equation}

Let $X,Y$ be real unit tangent vectors and let
\begin{equation}\label{eq:realcomplex}
 V=\frac{1}{\sqrt 2}(X-\sqrt{-1} JX),\qquad
 W=\frac{1}{\sqrt 2}(Y-\sqrt{-1} JY).
\end{equation}
By the K\"ahler identities $R(JX,JY)=R(X,Y)$ and
$R(X,Y)J=JR(X,Y)$, we have
\begin{equation}\label{eq:bis}
 \begin{aligned}
 H_\omega(V)&=Q(X,JX),\\
 B_\omega(V,W)&=\mathcal{R}(X\wedge JX,Y\wedge JY)\\
 &=-g(R(JX,JY)X,Y)-g(R(JY,X)JX,Y)\\
 &=Q(X,Y)+Q(X,JY),
 \end{aligned}
\end{equation}
where the third line follows from the first Bianchi identity applied to
$X,JX,JY$.
In particular, if the sectional curvature is nonpositive, then
$B_\omega(V,W)\leq 0$.

For a real orthonormal frame $\{E_a,JE_a\}_{a=1}^n$, we also have
\begin{equation}\label{eq:ricformtrace}
 \rho_\omega(X,Y)=\sum_{a=1}^n\mathcal{R}(X\wedge Y,E_a\wedge JE_a).
\end{equation}
Indeed, for $Y=JX$, the right-hand side equals $Ric_g(X,X)$ by
\eqref{eq:bis}. Since both sides of \eqref{eq:ricformtrace} are real
$(1,1)$-forms in $X,Y$, the assertion follows by polarization.

\begin{lemma}\label{lem:curvature}
Let $(M^n,\omega)$ be a K\"ahler manifold with nonpositive sectional
curvature. For any two unit vectors $V,W\in T^{1,0}_xM$, we have
\begin{equation}\label{2.8}
 |B_\omega(V,W)|^2\leq H_\omega(V)H_\omega(W).
\end{equation}
If $M$ is compact, set
\begin{equation}\label{eq:A}
 \Lambda=\max_{x\in M,\,|U|_\omega=1}\{-H_\omega(U)\},\qquad
 A=n\sqrt{1+\Lambda}.
\end{equation}
Then 
\begin{equation}\label{eq:introRic}
 0\leq-Ric_\omega(V,\bar V)\leq A\sqrt{-H_\omega(V)},\qquad
 |V|_\omega=1,
\end{equation}
where $A$ is a positive constant depending only on $(M,\omega)$. In particular, 
\begin{equation}\label{eq:nullity}
 R_\omega(V,\bar V,V,\bar V)=0 \quad\Longrightarrow\quad \rho_\omega(V,\bar V)=0.
\end{equation}
\end{lemma}

\begin{proof}
The proof of this lemma can be found in \cite[Proposition 1]{Zheng2} (see also \cite[formula (5)]{Sar}). For the reader's convenience, we give the full proof as follows.
Take $X,Y$ as in \eqref{eq:realcomplex}. For any $t\in\mathbb{R}$, set
\begin{equation}\label{eq:bivec}
 \begin{aligned}
 \xi_t&=(X+tY)\wedge(JX-tJY)\\
 &=X\wedge JX+t(Y\wedge JX-X\wedge JY)-t^2Y\wedge JY.
 \end{aligned}
\end{equation}
Let $\mathcal J$ be the involution on real two-vectors defined by
$\mathcal J(Z\wedge W)=JZ\wedge JW$. Since $R(JZ,JW)=R(Z,W)$,
we obtain
\[
 \mathcal{R}(\mathcal J\xi,\zeta)=\mathcal{R}(\xi,\zeta)=\mathcal{R}(\xi,\mathcal J\zeta).
\]
It follows that the $\mathcal J$-anti-invariant part of $\xi_t$
does not contribute to $\mathcal{R}(\xi_t,\xi_t)$. From \eqref{eq:bivec},
\[
 \frac{1}{2}(\xi_t+\mathcal J\xi_t)=X\wedge JX-t^2Y\wedge JY.
\]
Hence, by the nonpositivity of the sectional curvature and \eqref{eq:bis},
\begin{equation}\label{eq:polynomial}
 \begin{aligned}
 0&\geq Q(X+tY,JX-tJY)\\
  &=H_\omega(V)-2t^2B_\omega(V,W)+t^4H_\omega(W).
 \end{aligned}
\end{equation}

Set $a=-H_\omega(V)$, $b=-B_\omega(V,W)$ and $d=-H_\omega(W)$.
Then $a,b,d\geq0$. Putting $s=t^2$ in \eqref{eq:polynomial} gives
\begin{equation}\label{eq:quad}
 a-2bs+ds^2\geq0,\qquad s\geq0.
\end{equation}
If $d>0$, taking $s=b/d$ in \eqref{eq:quad} yields $b^2\leq ad$.
If $d=0$, letting $s$ tend to $+\infty$ in \eqref{eq:quad} gives $b=0$.
This proves \eqref{2.8}.

Now assume that $M$ is compact. Let $\{e_1,\ldots,e_n\}$ be a unitary
frame of $T^{1,0}_xM$ with $e_1=V$. Taking the trace and using \eqref{2.8}, we obtain
\begin{equation}\label{eq:Ricbound}
 \begin{aligned}
 0\leq-Ric_\omega(V,\bar V)
 &=\sum_{j=1}^n[-B_\omega(V,e_j)]\\
 &\leq\sqrt{-H_\omega(V)}
       \sum_{j=1}^n\sqrt{-H_\omega(e_j)}\\
 &\leq n\sqrt{\Lambda}\sqrt{-H_\omega(V)}.
 \end{aligned}
\end{equation}
This completes the proof.
\end{proof}

\section{Proof of the Main theorem}

In this section, we prove the implications $(2)\Rightarrow (4)$, $(2)\Rightarrow (5)$, $(1)\Rightarrow (2)$ in Theorem \ref{thm1.1}.

\subsection{Negative holomorphic sectional curvature in the conformal class}
\begin{lemma}\label{lem:positive}
Let $(M^n,\omega)$ be a compact K\"ahler manifold of general type with nonpositive sectional curvature. Then $K_M$ is ample. Moreover, there exist a smooth real-valued function $\varphi$ on $M$ with $\max_M\varphi=0$ and a
constant $\delta>0$ such that
\begin{equation}\label{3.1}
 -\rho_\omega+\sqrt{-1}\partial\bar{\partial}\varphi\geq\delta\omega.
\end{equation}
\end{lemma}
\begin{proof}
The ampleness of $K_M$ was proved by Zheng \cite[\S 2.4]{Zheng}. Next we prove \eqref{3.1}. Let $h_0$ be the Hermitian metric on $K_M$ induced by $\omega$, and let $h$ be a smooth Hermitian metric on $K_M$ with positive curvature form
$\eta=\sqrt{-1}\Theta_h$. In local holomorphic coordinates, write
$\omega=\sqrt{-1} g_{i\bar j}dz^i\wedge d\bar z^j$. With respect to the frame
$dz^1\wedge\cdots\wedge dz^n$, we have $h_0=(\det(g_{i\bar j}))^{-1}$
and hence
\begin{equation}\label{eq:h0}
 \sqrt{-1}\Theta_{h_0}=-\sqrt{-1}\partial\bar{\partial}\log h_0
 =\sqrt{-1}\partial\bar{\partial}\log\det(g_{i\bar j})=-\rho_\omega.
\end{equation}
Set $\varphi=-\log(h/h_0)$. Since $h/h_0$ is a global positive function,
$\varphi$ is well defined on $M$. It follows from \eqref{eq:h0} that
\begin{equation}\label{eq:potential}
 \eta=-\rho_\omega+\sqrt{-1}\partial\bar{\partial}\varphi.
\end{equation}
By compactness, there exists a constant $\delta>0$ such that
$\eta\geq\delta\omega$. Replacing $\varphi$ by
$\varphi-\max_M\varphi$, we complete the proof.
\end{proof}

\begin{lemma}\label{lem:key}
Let $A$ be given by
\eqref{eq:A} and fix $\varphi$ and $\delta$ as in
Lemma~\ref{lem:positive}. Set
\begin{equation}\label{eq:parameters}
 \lambda=\frac{2\delta}{A^2},\qquad \mu=\frac{\delta^2}{A^2}.
\end{equation}
Then for any $x\in M$ and any unit vector $V\in T_x^{1,0}M$, we have
\begin{equation}\label{eq:key}
 -H_\omega(V)+\lambda\varphi_{V\bar V}\geq\mu,
\end{equation}
where $\varphi_{V\bar V}=(\partial\bar{\partial}\varphi)(V,\bar V)$.
\end{lemma}

\begin{proof}
It follows from \eqref{eq:ricci}, \eqref{eq:potential} and
Lemma~\ref{lem:curvature} that
\begin{equation}\label{eq:levi}
 \begin{aligned}
 \varphi_{V\bar V}
 &=-\sqrt{-1}\eta(V,\bar V)+Ric_\omega(V,\bar V)\\
 &\geq\delta-A\sqrt{-H_\omega(V)}.
 \end{aligned}
\end{equation}
Combining \eqref{eq:parameters} with \eqref{eq:levi} yields
\begin{equation}\label{eq:square}
 \begin{aligned}
 -H_\omega(V)+\lambda\varphi_{V\bar V}
 &\geq -H_\omega(V)-\lambda A\sqrt{-H_\omega(V)}+\lambda\delta\\
 &=\left(\sqrt{-H_\omega(V)}-\frac{\lambda A}{2}\right)^2
       +\lambda\delta-\frac{\lambda^2 A^2}{4}\\
 &\geq\frac{\delta^2}{A^2}.
 \end{aligned}
\end{equation}
This proves \eqref{eq:key}.
\end{proof}
\begin{proof}[Proof of Theorem \ref{thm1.1} $(2)\Rightarrow (4)$]
For a Hermitian metric $h$, denote its Chern curvature tensor by
$R^{Ch}(h)$. In local holomorphic coordinates, we have
\begin{equation}\label{eq:chern}
 R^{Ch}_{i\bar j k\bar l}(h)=
 -\partial_i\partial_{\bar j}h_{k\bar l}
 +h^{p\bar q}\partial_i h_{k\bar q}\partial_{\bar j}h_{p\bar l}.
\end{equation}
For any
$u\in C^\infty(M)$, set $\widehat\omega=e^u\omega$. Since
$\widehat g_{k\bar l}=e^ug_{k\bar l}$, it follows from \eqref{eq:chern}
that
\begin{equation}\label{eq:conformal}
 R^{Ch}_{i\bar j k\bar l}(\hat\omega)
 =e^u\left(R_{i\bar j k\bar l}(\omega)-u_{i\bar j}g_{k\bar l}\right).
\end{equation}
Thus for any $\omega$-unit vector $V$,
\begin{equation}\label{eq:hsc}
 H^{Ch}_{\hat\omega}(V)
 =\frac{R^{Ch}(\hat\omega)(V,\bar V,V,\bar V)}
 {|V|_{\hat\omega}^4}
 =e^{-u}\big(H_\omega(V)-u_{V\bar V}\big).
\end{equation}
Taking $u=\lambda\varphi$ and using Lemma~\ref{lem:key}, we obtain
\begin{equation}\label{eq:neg}
 H^{Ch}_{\hat\omega}(V)\leq-\mu e^{-\lambda\varphi}\leq-\frac{\delta^2}{A^2}.
\end{equation}
This completes the proof.
\end{proof}

\begin{proof}[Proof of Corollary \ref{cor1.4}]
According to Theorem \ref{thm1.1}, there exists a Hermitian metric $\hat{\omega}=e^{\frac{2\delta}{A^2}\varphi}\omega$ with Chern holomorphic sectional curvature
\begin{align}
H^{Ch}_{\hat\omega}(V)\leq-\frac{\delta^2}{A^2}<0.
\end{align}
Recall that the curvature of $(\mathbb{D}, ds^2_{\mathbb{D}})$ is $-2$, and $\hat{g}$ is the Riemannian metric associated with $\hat{\omega}$, i.e., $\hat{\omega}(X,Y)=\hat{g}(JX,Y)$. Applying Yau's Schwarz lemma to the holomorphic map $f: (\mathbb{D}, ds^2_{\mathbb{D}}) \to (M, \hat{g})$, we obtain
\begin{align}
f^*{\hat{g}}\leq \frac{2A^2}{\delta^2}ds^2_{\mathbb{D}},
\end{align}
which implies
\begin{align}\label{3.14}
|f'(z)|_\omega^2\leq e^{-\frac{2\delta}{A^2}\min_M\varphi}\frac{2A^2}{\delta^2}\frac{1}{(1-|z|^2)^2}.
\end{align}
This finishes the proof of \eqref{1.1}. Moreover, according to the definition of $k_M(x, V)$, it follows from \eqref{3.14} that
\begin{align}
k_M(x, V)\geq e^{\frac{\delta}{A^2}\min_M\varphi}\frac{\delta}{\sqrt{2}A}|V|_\omega,
\end{align}
which proves \eqref{1.2}. In particular, it implies that $M$ is Kobayashi hyperbolic.
\end{proof}

\subsection{Negative holomorphic sectional curvature in the original class}
In this subsection, we will prove the implication $(2)\Rightarrow (5)$ in Theorem \ref{thm1.1}. More precisely, we prove the following theorem.

\begin{theorem}\label{thm:sameclass}
Let $(M^n,\omega)$ be a compact K\"ahler manifold of general type with
nonpositive sectional curvature. Then there exist a function
$u\in C^\infty(M,\mathbb{R})$ and constants $c,t_0>0$ such that, for
each $0<t<t_0$,
\begin{equation}\label{eq:classpath}
 \omega_t=\omega+t\,\sqrt{-1}\,\partial\bar\partial u>0,\qquad
 H_{\omega_t}(V)\le -ct\quad (0\ne V\in T^{1,0}M).
\end{equation}
In particular, $[\omega]$ contains a K\"ahler metric of strictly negative
holomorphic sectional curvature. Moreover, $\omega_t\to\omega$ in
$C^\infty$ as $t\downarrow0$.
\end{theorem}

\begin{proof}
Let $S$ be the unit sphere bundle of $T^{1,0}M$ with respect to $\omega$.
Set
\[
 Z=\{(x,V)\in S:H_\omega(V)=0\}.
\]
Both $S$ and $Z$ are compact. If $Z=\emptyset$, take $u=0$,
$t_0=1$ and $c=-\max_S H_\omega>0$. Suppose that $Z\ne\emptyset$.
By \eqref{eq:nullity} and \eqref{eq:potential}, for every $(x,V)\in Z$ we have
\begin{equation}\label{eq:nulllevi}
 (\partial\bar\partial\varphi)(V,\bar V)
 =-\sqrt{-1}\,\eta(V,\bar V)\ge\delta.
\end{equation}
We first compute the variation of curvature for an arbitrary smooth
real-valued function $u$ on $M$. Put
$\omega_t=\omega+t\sqrt{-1}\,\partial\bar\partial u$.
By compactness, $\omega_t$ is positive for $|t|$ sufficiently small.
Fix $(x,V)\in S$ and take holomorphic normal coordinates for $\omega$
at $x$. A constant unitary change of coordinates allows us to assume
that $\partial_1|_x=V$, since $V$ extends to a unitary basis.
The metric at $x$ remains the identity and its first derivatives
still vanish. We keep these coordinates fixed as $t$ varies.
Since $(g_t)_{i\bar j}=g_{i\bar j}+tu_{i\bar j}$, we have at $x$
\[
 \partial_1(g_t)_{1\bar\ell}=t u_{11\bar\ell},\qquad
 \partial_{\bar1}(g_t)_{k\bar1}=t u_{k\bar1\bar1}.
\]
The curvature formula therefore gives
\[
\begin{aligned}
 R_{\omega_t}(V,\bar V,V,\bar V)
 &=-\partial_1\partial_{\bar1}(g_t)_{1\bar1}
    +\sum_{k,\ell}(g_t)^{k\bar\ell}
      \partial_1(g_t)_{1\bar\ell}\,\partial_{\bar1}(g_t)_{k\bar1}\\
 &=R_\omega(V,\bar V,V,\bar V)-tu_{11\bar1\bar1}
    +t^2\sum_{k,\ell}(g_t)^{k\bar\ell}u_{11\bar\ell}u_{k\bar1\bar1}.
\end{aligned}
\]
The inverse metric depends smoothly on $t$. Hence
\[
 \left.\frac{d}{dt}R_{\omega_t}(V,\bar V,V,\bar V)\right|_{t=0}
 =-u_{11\bar1\bar1}(x).
\]
Applying this identity to $u=\varphi$, we see that
$\varphi_{11\bar1\bar1}(x)$ is the negative of a smooth function
of $(x,V)$ on $S$. Moreover, since the connection coefficients vanish
at $x$ in the chosen coordinates,
\[
 \varphi_{11\bar1}(x)
 =\big(\nabla_V(\partial\bar\partial\varphi)\big)(V,\bar V).
\]
By compactness of $S$, there is a constant $B>0$, independent of
$(x,V)$ and of the choice of normal coordinates with $\partial_1|_x=V$,
such that
\[
 |\varphi_{11\bar1}(x)|\le B,\qquad
 |\varphi_{11\bar1\bar1}(x)|\le B.
\]
We now take $u=e^{\tilde{A}\varphi}$, where $\tilde{A}>0$ is to be determined.
Subscripts denote ordinary partial derivatives. Differentiating twice
with respect to $z^1$ gives
\[
 u_1=\tilde{A}u\varphi_1,\qquad
 u_{11}=u\big(\tilde{A}\varphi_{11}+\tilde{A}^2\varphi_1^2\big).
\]
Taking complex conjugates, we obtain
\[
 u_{\bar1}=\tilde{A}u\varphi_{\bar1},\qquad
 u_{\bar1\bar1}=u\big(\tilde{A}\varphi_{\bar1\bar1}+\tilde{A}^2\varphi_{\bar1}^2\big).
\]
Differentiating $u_{11}$ with respect to $\bar z^1$ yields
\[
 u_{11\bar1}
 =u_{\bar1}\big(\tilde{A}\varphi_{11}+\tilde{A}^2\varphi_1^2\big)
   +u\big(\tilde{A}\varphi_{11\bar1}+2\tilde{A}^2\varphi_1\varphi_{1\bar1}\big).
\]
Differentiating once more with respect to $\bar z^1$, we obtain
\[
\begin{aligned}
 u_{11\bar1\bar1}
 &=u_{\bar1\bar1}\big(\tilde{A}\varphi_{11}+\tilde{A}^2\varphi_1^2\big)\\
 &\quad+2u_{\bar1}\big(\tilde{A}\varphi_{11\bar1}
                  +2\tilde{A}^2\varphi_1\varphi_{1\bar1}\big)\\
 &\quad+u\big(\tilde{A}\varphi_{11\bar1\bar1}
       +2\tilde{A}^2\varphi_{1\bar1}^2+2\tilde{A}^2\varphi_1\varphi_{1\bar1\bar1}\big).
\end{aligned}
\]
Substituting the expressions for $u_{\bar1}$ and $u_{\bar1\bar1}$
and dividing by $u$, we have
\[
\begin{aligned}
 e^{-\tilde{A}\varphi}u_{11\bar1\bar1}
 &=\big(\tilde{A}\varphi_{\bar1\bar1}+\tilde{A}^2\varphi_{\bar1}^2\big)
   \big(\tilde{A}\varphi_{11}+\tilde{A}^2\varphi_1^2\big)\\
 &\quad+\tilde{A}\varphi_{11\bar1\bar1}
       +2\tilde{A}^2\varphi_{1\bar1}^2+4\tilde{A}^3\varphi_{1\bar1}|\varphi_1|^2\\
 &\quad+2\tilde{A}^2\big(\varphi_{\bar1}\varphi_{11\bar1}
                 +\varphi_1\varphi_{1\bar1\bar1}\big).
\end{aligned}
\]
Since $\varphi$ is real-valued, $\varphi_{\bar1\bar1}=\overline{\varphi_{11}}$ and
\[
 \varphi_{\bar1}\varphi_{11\bar1}+\varphi_1\varphi_{1\bar1\bar1}
 =\varphi_{\bar1}\varphi_{11\bar1}+\overline{\varphi_{\bar1}\varphi_{11\bar1}}
 =2\operatorname{Re}(\varphi_{\bar1}\varphi_{11\bar1}).
\]
It follows that
\begin{equation}\label{eq:expfourth}
\begin{aligned}
 e^{-\tilde{A}\varphi}u_{11\bar1\bar1}
 &=\tilde{A}\varphi_{11\bar1\bar1}
     +\big|\tilde{A}\varphi_{11}+\tilde{A}^2\varphi_1^2\big|^2
     +2\tilde{A}^2\varphi_{1\bar1}^2\\
 &\quad+4\tilde{A}^3\varphi_{1\bar1}|\varphi_1|^2
       +4\tilde{A}^2\operatorname{Re}\big(\varphi_{\bar1}\varphi_{11\bar1}\big).
\end{aligned}
\end{equation}
For $(x,V)\in Z$, we have $\varphi_{1\bar1}(x)\ge\delta$ by
\eqref{eq:nulllevi}. Completing the square in the last two terms of
\eqref{eq:expfourth} gives
\[
\begin{aligned}
 &4\tilde{A}^3\varphi_{1\bar1}|\varphi_1|^2
    +4\tilde{A}^2\operatorname{Re}\big(\varphi_{\bar1}\varphi_{11\bar1}\big)\\
 &\quad=4\tilde{A}^3\varphi_{1\bar1}
     \left|\varphi_1+\frac{\varphi_{11\bar1}}{2\tilde{A}\varphi_{1\bar1}}\right|^2
     -\frac{\tilde{A}|\varphi_{11\bar1}|^2}{\varphi_{1\bar1}}
 \ge -\frac{\tilde{A}B^2}{\delta}.
\end{aligned}
\]
Combining this with $\varphi_{11\bar1\bar1}\ge-B$, we obtain on $Z$
\begin{equation}\label{eq:expfourthlower}
 e^{-\tilde{A}\varphi}u_{11\bar1\bar1}
 \ge 2\tilde{A}^2\delta^2-\tilde{A}\left(B+\frac{B^2}{\delta}\right).
\end{equation}
Fix $\tilde{A}>(B+B^2/\delta)/(2\delta^2)$. The right-hand side of
\eqref{eq:expfourthlower} is then positive. By the variation formula,
for every $(x,V)\in Z$ we have
\begin{equation}\label{eq:hscvariation}
 \left.\frac{d}{dt}R_{\omega_t}(V,\bar V,V,\bar V)\right|_{t=0}
 =-u_{11\bar1\bar1}(x)<0.
\end{equation}
By compactness of $Z$ and continuity of the derivative in
\eqref{eq:hscvariation}, there exist $a,t_0>0$ and an open neighborhood
$U$ of $Z$ in $S$ such that
\[
 \frac{d}{dt}R_{\omega_t}(V,\bar V,V,\bar V)\le-a,
 \qquad ((x,V)\in U,\ 0\le t<t_0).
\]
Integrating in $t$ and using $H_\omega\le0$, we get
$R_{\omega_t}(V,\bar V,V,\bar V)\le-at$ on $U$. On the compact set
$S\setminus U$, if nonempty, $H_\omega$ has a strictly negative
maximum. Since $R_{\omega_t}(V,\bar V,V,\bar V)+at$ converges uniformly
to $H_\omega(V)$ on $S$ as $t\to0$, the same bound holds on
$S\setminus U$ after decreasing $t_0$ if necessary.

We may further assume that $0<\omega_t\le2\omega$ for $0<t<t_0$.
Hence $|V|_{\omega_t}^4\le4$ on $S$ and
\[
 H_{\omega_t}(V)=\frac{R_{\omega_t}(V,\bar V,V,\bar V)}{|V|_{\omega_t}^4}
 \le-\frac{at}{4}.
\]
By homogeneity this holds for every nonzero $V$, proving
\eqref{eq:classpath} with $c=a/4$. Since
$\sqrt{-1}\,\partial\bar\partial u
 =\frac{\sqrt{-1}}{2}d(\bar\partial u-\partial u)$,
we have $[\omega_t]=[\omega]$. The $C^\infty$ convergence follows
from the definition of $\omega_t$.
\end{proof}

\subsection{Bigness of $K_M$ on compact Kobayashi hyperbolic K\"ahler manifolds with nonpositive sectional curvature} 
Kobayashi's conjecture asserts that every compact Kobayashi hyperbolic complex manifold has ample canonical bundle. OpenAI \cite[Theorem~1.1]{OpenAI} recently gave a proof in the K\"ahler case. For a detailed exposition of this proof, see Iwai \cite{Iwai}. Subsequently, Qin and Tian \cite[Theorem~A]{QinTian} removed the K\"ahler assumption. In particular, every such manifold is of general type, without any curvature assumption. In this subsection, using only the classical results in \cite{Zheng}, we prove that a Kobayashi hyperbolic K\"ahler manifold with nonpositive sectional curvature is of general type (equivalently, $K_M$ is big).

\begin{proof}[Proof of Theorem \ref{thm1.1} $(1)\Rightarrow (2)$] 
Since the sectional curvature is nonpositive, we have $Ric_g\leq 0$. We claim that $Ric_g$ is negative definite at some point of $M$. If not, then
$\ker Ric_g$ has positive dimension at every point of $M$.

Let $U$ be the nonempty open subset of $M$ on which $Ric_g$ attains its maximal rank. By \cite[Lemma 1]{Zheng}, the kernel of $Ric_g$ defines
a totally geodesic foliation on $U$ with flat leaves. Since this distribution coincides with the nullity distribution of the curvature tensor on $U$ and $M$ is complete, each leaf is complete by
Ferus' theorem \cite{Ferus}.

Let $L$ be a leaf. Since $Ric_g$ is $J$-invariant, $TL$ is invariant under $J$. Thus $L$ is a complete flat K\"ahler manifold of positive complex dimension. Its universal cover is holomorphically isometric to $\mathbb{C}^{\dim_{\mathbb{C}} L}$.
Restricting the covering map to a complex line and composing it with the immersion of $L$ into $M$, we obtain a nonconstant holomorphic map
\[
  \mathbb{C}\longrightarrow L\longrightarrow M.
\]
This contradicts the Kobayashi hyperbolicity of $M$. Therefore, $Ric_g$ is negative definite at some point of $M$. By \cite[Lemma 2]{Zheng}, $M$ is of general type. Equivalently, $K_M$ is big.
\end{proof}

\section*{Statements and Declarations}

\textbf{Use of AI.} During the preparation of this paper, the authors used ChatGPT (6.3 Astra) to assist with developing mathematical arguments, verifying computations, reviewing the literature, and improving the presentation of the manuscript. The authors take full responsibility for the content and mathematical correctness of this paper.

\textbf{Data availability.} No data was used for the research described in the article.

\textbf{Conflict of interest.}  The authors state that there is no conflict of interest. The authors have no relevant financial or non-financial interests to disclose.

\bigskip

Yuxin Dong

School of Mathematical Sciences,

Fudan University,

Shanghai, 200433, P. R. China,

yxdong@fudan.edu.cn

\bigskip

Weike Yu

School of Mathematical Sciences,

Ministry of Education Key Laboratory of NSLSCS,

Nanjing Normal University,

Nanjing, 210023, Jiangsu, P. R. China,

wkyu2018@outlook.com

\bigskip

\end{document}